\documentclass[11pt,letterpaper]{article}

\usepackage[left=72pt,right=65pt,top=84pt,bottom=96pt]{geometry}
\usepackage{amsmath,amssymb,amsthm,tikz}
\usepackage[utf8]{inputenc}
\usepackage{microtype}
\newtheorem{theorem}{Theorem}[section]
\newtheorem{proposition}[theorem]{Proposition}

\newtheorem{lemma}[theorem]{Lemma}
\newtheorem{claim}[theorem]{Claim}
\theoremstyle{remark}
\newtheorem{remark}[theorem]{Remark}

\title{Hamilton transversals and Hamilton universality in 
randomly perturbed dense graphs}
\author{Elad Aigner-Horev\thanks{Department of Computer Science, Ariel University, Ariel 40700, Israel. Email: \texttt{horev@ariel.ac.il}.}\hspace{20pt}Dan Hefetz\thanks{Department of Computer Science, Ariel University, Ariel 40700, Israel. Email: \texttt{danhe@ariel.ac.il}.}}

\begin{document}
\maketitle

\begin{abstract}
A sequence $(H_1, \ldots, H_n)$ of graphs with common vertex-set $[n]$ is said to admit a Hamilton transversal if there exists a cycle $H$ on $[n]$ and a bijection $\varphi : E(H) \to [n]$ such that $e \in E(H_{\varphi(e)})$ holds for every $e \in E(H)$. The sequence $(H_1, \ldots, H_n)$ is said to be Hamilton-universal if for every mapping $\chi : [n] \to [n]$ there exists a cyclic ordering $v_1, \ldots, v_n$ of $[n]$ such that $v_i v_{i+1} \in E(H_{\chi(i)})$ for every $i \in [n]$, where $v_{n+1}=v_1$.

Let $G_1, \ldots, G_n$ be graphs with common vertex-set $[n]$ and minimum degree $\delta(G_i) \geq \delta n$ for every $i \in [n]$, where $0 < \delta < 1/2$ is a constant. Let $R_1, \ldots, R_n$ be independent samples of $\mathbb{G}(n,p)$. We prove that there exists a constant $K := K(\delta)$ such that asymptotically almost surely $(G_1 \cup R_1, \ldots, G_n \cup R_n)$ admits a Hamilton transversal if $p \geq K/n^2$ and is asymptotically almost surely Hamilton-universal if $p \geq K/n$. Both results are optimal up to the value of $K$.
\end{abstract}

\section{Introduction}
A hybrid model, combining a deterministic \emph{seed} with random \emph{noise}, was introduced by Bohman, Frieze, and Martin~\cite{BFM} and has attracted much attention since (see, e.g., \cite{ADHLlarge, ADHLsmall, AHKminor, AHL, BTW, BFKM, boettcher1, boettcher2, kks16, kks17}). This model consists of a union $G \cup R$ of two graphs; the resulting graph is said to be a \emph{randomly perturbed graph}. Here $G$ is an $n$-vertex graph with minimum degree $\delta(G) \geq \delta n$ for some constant $\delta > 0$, and  $R \sim \mathbb{G}(n,p)$. Bohman, Frieze, and Martin~\cite{BFM} proved that if $p \ge C/n$ for a sufficiently large constant $C := C(\delta)$, then $G \cup R$ is asymptotically almost surely (a.a.s. hereafter) Hamiltonian. This lower bound on $p$ undershoots the threshold for Hamiltonicity in $\mathbb{G}(n,p)$ by a logarithmic factor; it is sharp up to the value of $C$ for any $\delta < 1/2$ --- for $\delta \geq 1/2$ no random edges are needed by Dirac's classic Hamiltonicity criterion~\cite{Dirac}. An extension of this result, applicable to non-constant values of $\delta := \delta(n)$, was subsequently proved by Hahn-Klimroth, Maesaka, Mogge, Mohr, and Parczyk in~\cite{HMMMP}. Additional related results show that an upper bound on the independence number of $G$ allows for much sparser perturbations~\cite{AHK, BFM}.

Another extension of the aforementioned result of~\cite{BFM} was obtained by Anastos and Frieze~\cite{AF}, who initiated the study of rainbow Hamilton cycles in randomly edge-coloured randomly perturbed graphs. A cycle in an edge-coloured graph is said to be \emph{rainbow} if its edges are assigned pairwise distinct colours. Anastos and Frieze~\cite{AF} proved that if $G$ is an $n$-vertex graph with minimum degree $\delta(G) \ge \delta n$ for some constant $0<\delta<1/2$, $R \sim \mathbb{G}(n,p)$, where $p \ge C/n$ for some sufficiently large constant $C$, and the edges of $G\cup R$ are $r$-coloured independently and uniformly at random, where $r \ge (120-20\log\delta) n$, then a.a.s. $G\cup R$ admits a rainbow Hamilton cycle. The lower bound on $r$ in their result was subsequently improved by the authors~\cite{AH} to the asymptotically optimal $r \ge (1 + \alpha)n$, where $\alpha > 0$ is arbitrarily small yet fixed and $C > 0$, and then by Katsamaktsis, Letzter, and Sgueglia~\cite{KLS} to the optimal $r = n$.

In this paper, we consider another well-studied notion of rainbow Hamilton cycles. Let $(G_1, \ldots, G_n)$ be a collection of not necessarily distinct graphs such that $V(G_i) = [n]$ for every $1\le i\le n$, where $[n] := \{1, \ldots, n\}$. Let $H$ be a graph with vertex-set $V(H) \subseteq [n]$ and at most $n$ edges, and let $\varphi : E(H) \to [n]$ be an injection. Then, the pair $(H, \varphi)$ is said to be a \emph{partial transversal} of $(G_1, \ldots, G_n)$ if $e \in E\bigl(G_{\varphi(e)}\bigr)$ holds for every $e\in E(H)$. If, additionally, $|E(H)| = n$ (and thus $\varphi$ is a bijection), then $(H,\varphi)$ is said to be a \emph{transversal} of $(G_1, \ldots, G_n)$. Sometimes, when the function $\varphi$ is clear from the context, we abbreviate $(H,\varphi)$ to $H$. If there is no risk of confusion we may also abbreviate \emph{partial transversal} to \emph{transversal}. Note that by taking a separate copy $(e,i)$ of colour $i$ for every $i \in [n]$ and $e \in E(G_i)$, we may view a transversal $(H, \varphi)$ of $(G_1, \ldots, G_n)$ as a rainbow copy of $H$ in the resulting multigraph, using the copies $(e,\varphi(e))$ for $e \in E(H)$. With this view in mind, the elements of $\varphi(E(H))$ are said to be the \emph{colours associated with} $H$. We are mostly interested in the case $H=C_n$, i.e., in a transversal (or rainbow) Hamilton cycle, but will also consider partial transversals that are paths and cycles.

Confirming a conjecture of Aharoni~\cite{ADHMS}, Joos and Kim~\cite{JK} proved a transversal strengthening of Dirac's theorem. That is, they proved that if $G_1, \ldots, G_n$ are graphs with common vertex-set $[n]$, where $n \geq 3$, and $\delta(G_i)\ge n/2$ holds for every $1\le i\le n$, then $(G_1, \ldots, G_n)$ admits a transversal Hamilton cycle. This result has sparked a lot of interest and related research on transversal subgraphs in graph sequences (see, e.g., the survey~\cite{SWW} and the many references therein).

Several random graph variants of the aforementioned result of Joos and Kim~\cite{JK} were proved. Ferber, Han, and Mao~\cite{FHM} proved that if $R_1, \ldots, R_n$ are independent samples of $\mathbb{G}(n,p)$, with $p = \omega(\log n/n)$, then a.a.s. for every choice of spanning subgraphs $H_i \subseteq R_i$ of minimum degree $\delta(H_i) \ge (1/2 + \varepsilon) n p$, where $\varepsilon > 0$ is an arbitrarily small constant, $(H_1, \ldots, H_n)$ admits a transversal Hamilton cycle. Anastos and Chakraborti~\cite{AC} proved that if $G$ is a Dirac graph with vertex-set $[n]$ and $R_1, \ldots, R_n$ are independent samples of $\mathbb{G}(n,p)$, where $p \ge c \log n/n^2$ for a sufficiently large constant $c$, then a.a.s. $(G \cap R_1, \ldots, G \cap R_n)$ admits a transversal Hamilton cycle. Anastos and Chakraborti~\cite{AC} also proved the complementary statement that if $G_1, \ldots, G_n$ are Dirac graphs with common vertex-set $[n]$ and $R \sim \mathbb{G}(n,p)$, where $p \ge c \log n/n$ for a sufficiently large constant $c$, then a.a.s. $(G_1 \cap R, \ldots, G_n \cap R)$ admits a transversal Hamilton cycle. Both results are optimal up to the values of $c$. A more complicated picture emerges for $(G_1 \cap R_1, \ldots, G_n \cap R_n)$.

Our first main result is a criterion for the a.a.s. existence of a Hamilton transversal in sequences of randomly perturbed dense graphs.

\begin{theorem}\label{th::transversal}
For every constant $0 < \delta < 1/2$ there exists a constant $K$ such that the following holds. Let $G_1, \ldots, G_n$ be graphs with common vertex-set $[n]$ and minimum degree $\delta(G_i) \geq \delta n$ for every $i \in [n]$. Let $R_1, \ldots, R_n$ be independent samples of $\mathbb{G}(n,p)$, where $p \geq K/n^2$. Then, a.a.s. $(G_1 \cup R_1, \ldots, G_n \cup R_n)$ admits a transversal Hamilton cycle.
\end{theorem}

\begin{remark}
Theorem~\ref{th::transversal} is best possible up to the value of the constant $K$. Let $a = \lceil \delta n \rceil$ and let $G_1 =  \ldots = G_n = K_{a, n-a}$; let $A$ denote the part of $K_{a, n-a}$ of size $a$ and let $B$ denote its part of size $n-a$. Set $K = 1 - 2 \delta > 0$, $p = K/n^2$, let $R_1, \ldots, R_n$ be independent samples of $\mathbb{G}(n,p)$, and let $R = R_1 \cup \ldots \cup R_n$. Any transversal Hamilton cycle in $(G_1 \cup R_1, \ldots, G_n \cup R_n)$ is a Hamilton cycle of $G_1 \cup R$. Any Hamilton cycle of $G_1 \cup R$ has at most $2a$ edges incident with $A$ and thus at least $n - 2a$ edges inside $B$. However, $\sum_{i=1}^n e(R_i)$ is distributed binomially with expectation $n \binom{n}{2} K/n^2 = K(n-1)/2$. It thus follows by a standard application of Chernoff's inequality (see, e.g.,~\cite{JLR}) that a.a.s. $e_R(B) \leq \sum_{i=1}^n e(R_i) \leq 3 K n/4 < n - 2a$.
\end{remark}

A strengthening of the notion of a transversal was introduced in~\cite{BMPS}. A sequence $(G_1,\ldots,G_n)$ of not necessarily distinct graphs such that $V(G_i) = [n]$ for every $1\le i\le n$ is said to be \emph{Hamilton-universal} if for every mapping $\chi:[n]\to[n]$ there is a cyclic ordering $v_1,\ldots,v_n$ of the vertices such that $v_i v_{i+1} \in E(G_{\chi(i)})$ for every $i \in [n]$, where $v_{n+1}=v_1$. Note that the existence of a Hamilton transversal is equivalent to the existence of one bijection $\chi:[n]\to[n]$ for which there is a Hamilton cycle whose $i$th edge is in $E(G_{\chi(i)})$ for every $i \in [n]$. Hence, universality is indeed a stronger property than the existence of a Hamilton transversal.

Bowtell, Morris, Pehova, and Staden~\cite{BMPS} proved an asymptotically optimal universality strengthening of Dirac's theorem. That is, they proved that if $(G_1, \ldots, G_n)$ is a sequence of graphs on the common vertex-set $[n]$, where $n$ is sufficiently large, and $\delta(G_i) \ge (1/2 + \gamma) n$ holds for every $1\le i\le n$, where $\gamma > 0$ is an arbitrarily small constant, then $(G_1, \ldots, G_n)$ is Hamilton-universal. As noted in~\cite[Section~1.4]{BMPS}, a construction of Gupta, Hamann, Parczyk, and Sgueglia shows that the so-called Dirac bound of $\delta(G_i) \geq n/2$ is not sufficient for Hamilton-universality. 


Christoph, Martinsson, and Milojevi\'c~\cite{CMM} proved the following Hamilton-universality result for random graphs. Let $R_1, \ldots, R_n$ be independent samples of $\mathbb{G}(n,p)$, where $p \ge C \log n/n$ for a sufficiently large constant $C$. Then, $(R_1, \ldots, R_n)$ is a.a.s. Hamilton-universal.

Our second main result is a Hamilton universality theorem for sequences of randomly perturbed dense graphs.

\begin{theorem}\label{th::universal}
For every constant $0 < \delta < 1/2$ there exists a constant $K$ such that the following holds. Let $G_1, \ldots, G_n$ be graphs with common vertex-set $[n]$ and minimum degree $\delta(G_i) \geq \delta n$ for every $i \in [n]$. Let $R_1, \ldots, R_n$ be independent samples of $\mathbb{G}(n,p)$, where $p \geq K/n$. Then, a.a.s. $(G_1 \cup R_1, \ldots, G_n \cup R_n)$ is Hamilton-universal.
\end{theorem}

\begin{remark}
Theorem~\ref{th::universal} is best possible up to the value of the constant $K$. Indeed, taking $\chi$ to be a constant function retrieves the result of Bohman, Frieze, and Martin~\cite{BFM} which is known to be tight up to the value of $K$.  
\end{remark}

The rest of this paper is organised as follows. In Section~\ref{sec::prelim} we introduce some terminology, notation, and standard tools to be used in the following sections. In Section~\ref{sec::transversal} we prove our first main result, namely Theorem~\ref{th::transversal}. In Section~\ref{sec::universal} we prove our second main result, namely Theorem~\ref{th::universal}.

\section{Preliminaries} \label{sec::prelim}
For the sake of simplicity and clarity of presentation, we do not make a particular effort to optimize the constants obtained in some of our proofs.   Most of our results are asymptotic in nature and whenever necessary, we assume that the number of vertices $n$ is sufficiently large. Throughout this paper, $\log$ stands for the natural logarithm, unless explicitly stated otherwise. Our graph-theoretic notation is standard; in particular, we use the following.


For a graph $G$, let $V(G)$ and $E(G)$ denote its sets of vertices and edges respectively, and let $e(G) = |E(G)|$. For a set $A \subseteq V(G)$, let $E_G(A)$ denote the set of edges of $G$ with both endpoints in $A$ and let $e_G(A) = |E_G(A)|$. For disjoint sets $A, B \subseteq  V(G)$, let $E_G(A, B)$ denote the set of edges of $G$ with one endpoint in $A$ and one endpoint in $B$, and let $e_G(A, B) = |E_G(A, B)|$. Let $G[A,B]$ denote the bipartite subgraph of $G$ with vertex-set $A \cup B$ and edge-set $E_G(A, B)$. For a set $S \subseteq V(G)$, let $N_G(S) = \{v \in V(G) \setminus S : \exists u \in S \textrm{ such that } uv \in E(G)\}$ denote the \emph{external neighbourhood} of $S$ in $G$. For a vertex $u \in V(G)$ we abbreviate $N_G(\{u\})$ to $N_G(u)$ and let $\textrm{deg}_G(u) = |N_G(u)|$ denote the degree of $u$ in $G$. The maximum degree of a graph $G$ is $\Delta(G) = \max\{\textrm{deg}_G(u) : u \in V(G)\}$, and the minimum degree of a graph $G$ is $\delta(G) = \min \{\textrm{deg}_G(u) : u \in V(G)\}$. For a vertex $u \in V(G)$ and a set $S \subseteq V(G)$, let $N_G(u, S) = N_G(u) \cap S$ and let $\textrm{deg}_G(u, S) = |N_G(u, S)|$. The length of a path or a cycle is the number of its edges. For a positive integer $n$, let $S_n$ denote the set of all permutations of $[n]$.

We will use the following standard Chernoff bound (see, e.g.,~\cite{JLR}).
\begin{theorem} \label{th::HypergeometricChernoff}
    Let $X$ be a random variable having a hypergeometric distribution with $\mathbb{E}(X)>0$ and let $t > 0$. Then
    $$
    \mathbb{P}(X \leq \mathbb{E}(X) - t) \leq \exp \left(- \frac{t^2}{2 \mathbb{E}(X)} \right). 
    $$
\end{theorem}

We will also require Janson's inequality (see, e.g., Theorem 2.14 in~\cite{JLR}).
\begin{theorem} \label{th::Janson}
Let $\Gamma$ be a finite set, let $\mathcal{S}$ be a finite indexed family $(A_i)_{i \in I}$ of (not necessarily distinct) subsets of $\Gamma$ and let $\Gamma_p$ be a random set obtained from $\Gamma$ by selecting every element of $\Gamma$ independently, with probability $p$. For every $i \in I$, let $I_i$ denote the indicator random variable for the event  $A_i \subseteq \Gamma_p$. Let $X = \sum_{i \in I} I_i$, let $\mu = {\mathbb E}(X)$, and let $\overline\Delta = \sum_{(i,j) \in I^2 : A_i \cap A_j \neq \varnothing} {\mathbb E}(I_i I_j)$, where ordered pairs are counted, including the diagonal for non-empty sets. If $\overline\Delta > 0$, then 
$$
\mathbb{P}(X = 0) \leq \exp \left(- \frac{\mu^2}{2 \overline\Delta} \right) \,.
$$
\end{theorem} 

The following concentration result will be used in our proof of Theorem~\ref{th::transversal}; it is a special case of Theorem 3.7 from~\cite{McDiarmid} which is tailored to our needs.
\begin{theorem} \label{th::PermutationAzuma}
    Let $\pi, \sigma \in S_n$ be drawn independently and uniformly at random, and let $f : S_n \times S_n \to \mathbb{R}$. Let $a,b \geq 0$ be real numbers satisfying $a^2 + b^2 > 0$. Suppose that exchanging any two entries of $\pi$ while keeping $\sigma$ fixed changes $f$ by at most $a$. Similarly, suppose that exchanging any two entries of $\sigma$ while keeping $\pi$ fixed changes $f$ by at most $b$. Then, 
    $$
    \mathbb{P}(f(\pi, \sigma) \leq \mathbb{E}(f(\pi, \sigma)) - t) \leq \exp \left(- \frac{2 t^2}{n (a^2 + b^2)} \right)
    $$
    holds for any $t > 0$.
\end{theorem}

\section{Hamilton transversals in sequences of randomly perturbed graphs} \label{sec::transversal}
In this section, we prove Theorem~\ref{th::transversal}. This section is divided into several subsections, introducing the various tools used in our proof.

\subsection{Transversal DFS}
In this section, we describe an adaptation of the well-known DFS algorithm, to which we refer as transversal DFS (TDFS for brevity, hereafter), fit for sequences of graphs. We then employ TDFS in order to produce long partial  transversal paths and cycles. In particular, the main result of this section is Proposition~\ref{prop:dfs}, stated below, which can be viewed as a transversal extension of Proposition 2.2 from~\cite{krivelevich-book}.

\bigskip

\noindent\textbf{TDFS algorithm.} The input of the TDFS algorithm consists of a sequence $(G_1, \ldots, G_n)$ of graphs with common vertex-set $[n]$ and a permutation $\pi \in S_n$. During its execution, the algorithm maintains three sets of vertices, namely $S$, $T$ and $U$, as well as a set of used indices, referred to as \emph{colours} hereafter, denoted by $L$. The set $S$ consists of all vertices in $[n]$ whose exploration is complete; the set $T$ consists of all vertices in $[n]$ that have not yet been  visited; finally, $U :=[n] \setminus(S \cup T)$. The members of $U$ are kept in a stack. Given $U = \{u_1,u_2,\ldots,u_t\}$, we maintain the convention that for every $1\leq i<j\leq t$ the vertex $u_i$ is pushed into $U$ prior to $u_j$. 

Initially $S = U = L = \varnothing$ and $T=[n]$; TDFS proceeds in rounds until $T = U = \varnothing$ and $S = [n]$. In rounds for which $U=\varnothing$ (but $T \neq \varnothing$), TDFS chooses the first vertex in $T$ (according to $\pi$), deletes it from $T$, and pushes it into $U$. In each round for which $U \neq \varnothing$, the following actions are performed. Let $U=\{u_1,u_2,\ldots,u_t\}$ and $T=\{w_1,\ldots,w_m\}$, where the elements of $T$ are ordered according to $\pi$ (that is, $\pi(w_i)<\pi(w_j)$ if and only if $i<j$). If there exist $i \in [m]$ and $j \in [n] \setminus L$ such that $u_t w_i \in E(G_j)$, then for the smallest such $i$ the vertex $w_i$ is removed from $T$ and pushed into $U$, and some such $j$ is assigned to $u_t w_i$ and added to $L$. If no such $i$ is found, then $u_t$ is popped out of $U$ and added to $S$. This applies in particular when $T=\varnothing$, using the convention $[0] = \varnothing$.

The following properties are maintained by TDFS.
\begin{description}
\item[(D1)] In every round of the algorithm, either one vertex is moved from $T$ to $U$ or one vertex is moved from $U$ to $S$.

\item[(D2)] $|L| \leq \max \{0, |S| + |U| - 1 \}$ holds at any point during the execution of the algorithm.

\item[(D3)] If $U$ is non-empty and its stack order is $u_1, \ldots, u_t$, then $u_1 u_2 \ldots u_t$ is a partial transversal path in $(G_1, \ldots, G_n)$.

\item[(D4)] At any point during the execution of the algorithm $E_{G_i}(S,T) = \varnothing$ holds for any $i \in [n] \setminus L$.
\end{description}

While Properties (D1), (D3) and (D4) are immediate, Property (D2) merits a brief explanation. A colour is added to $L$ precisely when some vertex is pushed into a presently non-empty $U$. Any such vertex was either moved to $S$ or is still in $U$. Hence $|L|=|S|+|U|-r$, where $r$ counts pushes into an empty stack and is at least one after the first push. 


We are ready to state and prove the main result of this section.

\begin{proposition}\label{prop:dfs}
Let $k$ and $n$ be positive integers satisfying $n \geq 4k+3$. Let $G_1, \ldots, G_n$ be graphs with common vertex-set $[n]$. Suppose that for every pair of disjoint vertex sets $A, B \subseteq [n]$, each of size $k$, and for every $I \subseteq [n]$ of size $k$, there exist $a \in A$, $b \in B$, and $i \in I$ such that $ab \in E(G_i)$. Then,  
\begin{enumerate}
    \item [\emph{(a)}] $(G_1, \ldots, G_n)$ admits a partial transversal path of length at least $n - 2k$; 

    \item [\emph{(b)}] $(G_1, \ldots, G_n)$ admits a partial transversal cycle of length at least $n - 4k$.
\end{enumerate}
\end{proposition}

\begin{proof}
Run TDFS with $(G_1, \ldots, G_n)$ and an arbitrary permutation $\pi\in S_n$. Consider the moment in time during the execution of the algorithm at which $|S| = |T|$; such a moment must exist by Property (D1). Suppose for a contradiction that $|T| \geq k$. Since $|L| \leq |S| + |U| - 1 \leq n-k$ holds by Property (D2), it follows by the premise of the proposition that there exists some $i \in [n] \setminus L$ such that $E_{G_i}(S,T) \neq \varnothing$, contrary to Property (D4). We conclude that $|S|=|T|\leq k-1$, which in turn implies that $|U| \geq n-2k+2$. The proof of Part (a) is now complete since $U$ spans a partial transversal path in $(G_1, \ldots, G_n)$ by Property (D3). As for Part (b), let $t = n - 2k + 1$ and let $P = (u_1, \ldots, u_t)$ be a partial transversal path in $(G_1, \ldots, G_n)$; such a path exists by Part (a). Let $J$ denote the set of colours associated with the edges of $P$. Since $|J|=t-1$, there are $2k$ unused colours. Let $I \subseteq [n] \setminus J$ be an arbitrary set of size $k$. Let $A = \{u_1, \ldots, u_k\}$ and let $B = \{u_{t-k+1}, \ldots, u_t\}$. It follows by the premise of the proposition that there exist $u_i \in A$, $u_j \in B$, and $r \in I$ such that $u_i u_j \in E(G_r)$. Then, $(u_i, u_{i+1}, \ldots, u_j, u_i)$ is a partial transversal cycle in $(G_1, \ldots, G_n)$ of length $j-i+1 \geq t-2k+2=n-4k+3$.
\end{proof}

\subsection{Sequences of random graphs}

\begin{lemma}\label{lem::randomSequence}
For every $0 < \varepsilon < 1/2$ there exists a constant $K$ such that the following holds. Let $R_1, \ldots, R_n$ be independent samples of $\mathbb{G}(n,p)$, where $p \geq K/n^2$. Then, a.a.s. for every pair of disjoint vertex sets $A, B \subseteq [n]$, each of size $k := \lceil \varepsilon n \rceil$, and for every $I \subseteq [n]$ of size $k$, there exist $a \in A$, $b \in B$, and $i \in I$ such that $ab \in E(R_i)$.
\end{lemma}

\begin{proof}
For every pair of distinct vertices $u, v \in [n]$ and any index $i \in [n]$, let $X_{\{u,v\}}^i$ be the indicator random variable for the event $uv \in E(R_i)$; note that all of these random variables are mutually independent. Hence, for any fixed disjoint vertex sets $A, B \subseteq [n]$ and any index set $I \subseteq [n]$, all three sets being of size $k$, the probability that $E_{R_i}(A,B) = \varnothing$ holds for every $i \in I$ is $(1 - p)^{k^3}$. A union bound over all relevant triples $A, B, I$ then shows that the probability that $\bigcup_{i \in I} E_{R_i}(A,B) = \varnothing$ holds for some such triple is at most
\begin{align*}
    \binom{n}{k}^3 (1 - p)^{k^3} \leq \left(\frac{e n}{\varepsilon n} \right)^{3k} e^{- p k^3} \leq \exp \left(3k \log (e/\varepsilon) - K \varepsilon^2 k \right) = o(1), 
\end{align*}
where the last equality holds for $K > 3 \varepsilon^{-2} \log (e/\varepsilon)$.
\end{proof}

\subsection{Proof of Theorem~\ref{th::transversal}}
Our proof of Theorem~\ref{th::transversal} builds on the arguments of~\cite{AH}; it consists of two steps. The first is to construct a long transversal cycle $C$ in $(R_1, \ldots, R_n)$; this is achieved a.a.s. via Proposition~\ref{prop:dfs} and Lemma~\ref{lem::randomSequence}. The second is to extend $C$ to a Hamilton transversal. This is done by absorbing the vertices of $[n] \setminus V(C)$ one by one. Prior to proving Theorem~\ref{th::transversal}, we describe the simple absorption mechanism we use.   

\bigskip

\noindent\textbf{Absorbers.} 
Let $C = (u_1, \ldots, u_m, u_1)$ be a transversal cycle in $(R_1, \ldots, R_n)$ and let $J \subseteq [n]$ be the set of colours associated with the edges of $C$. Let $G_1, \ldots, G_n$ be graphs with common vertex-set $[n]$. An edge $u_i u_{i+1} \in E(C)$, where $u_{m+1} = u_1$, whose associated colour is $j$ is said to be an \emph{absorber} for the pair $(x,c)$, where $x \in [n] \setminus V(C)$ is a vertex and $c \in [n] \setminus J$ is a colour, if $u_i x \in E(G_c)$ and $x u_{i+1} \in E(G_j)$. If such an absorber exists, then $(u_1, \ldots, u_i, x, u_{i+1}, \ldots, u_m, u_1)$ is a transversal cycle in $(G_1 \cup R_1, \ldots, G_n \cup R_n)$ with vertex-set $V(C) \cup \{x\}$ and colour set $J \cup \{c\}$.

We are ready to prove the main result of this section.

\begin{proof}[Proof of Theorem~\ref{th::transversal}]
Let $\varepsilon = \delta^2/20$, let $k = \lceil \varepsilon n \rceil$, and let $K$ be the constant whose existence is ensured by Lemma~\ref{lem::randomSequence}. Let $R'_1, \ldots, R'_n$ be independent samples of $\mathbb{G}(n,p)$, where $p \geq K/n^2$. Let $C'$ be a transversal cycle of length $\ell \geq n - 4k$ in $(R'_1, \ldots, R'_n)$; such a cycle exists a.a.s. by Lemma~\ref{lem::randomSequence} and by Proposition~\ref{prop:dfs}. Let $L'$ denote the set of colours that are associated with the edges of $C'$. Let $\pi, \sigma \in S_n$ be two permutations of $[n]$ drawn independently and uniformly at random, independently of $(R'_1, \ldots, R'_n)$; we use $\pi$ to relabel the vertices and $\sigma$ to relabel the colours. For every $i \in [n]$, let $R_i = \pi \left(R'_{\sigma^{-1}(i)} \right)$, that is, for every $u, v, i \in [n]$ the edge $uv$ is in $E \left(R'_i \right)$ if and only if $\pi(u) \pi(v) \in E \left(R_{\sigma(i)} \right)$; note that, unconditionally, $R_1, \ldots, R_n$ are independent samples of $\mathbb{G}(n,p)$. Additionally, let $L = \sigma(L')$ and let $C = (u_1, \ldots, u_{\ell})$ be the transversal cycle in $(R_1, \ldots, R_n)$ which corresponds to $C'$. The following claim allows us to extend $C$ to a Hamilton transversal of $(G_1 \cup R_1, \ldots, G_n \cup R_n)$.         

\begin{claim} \label{cl::manyAbsorbers}
    For every such realisation of $(R'_1, \ldots, R'_n)$ and choice of $C'$, the probability over $\pi$ and $\sigma$ that every pair $(x, c) \in ([n] \setminus V(C)) \times ([n] \setminus L)$ has at least $\delta^2 n/4$ absorbers in $C$ is at least $1 - n^2 \exp (- \delta^4 n/160)$. 
\end{claim}


\begin{proof}
   If $\ell=n$, the claim is vacuous. Suppose then that $\ell<n$ and fix an arbitrary pair $(x, c) \in [n] \times [n]$. Let $\mathcal{E} := \mathcal{E}(x,c)$ denote the event that $x \notin V(C)$ and $c \notin L$. 
   For every $1 \leq i \leq \ell$, let $j(i)$ denote the colour associated with $u_i u_{i+1}$, where $u_{\ell+1} = u_1$. Conditioning on $\mathcal{E}$ (if it does not occur, then there is nothing to prove for the pair $(x, c)$), we may view $(u_1,\ldots,u_\ell)$ and $(j(1),\ldots,j(\ell))$ as the first $\ell$ entries of two independent uniformly random permutations of $[n]\setminus\{x\}$ and $[n] \setminus \{c\}$, respectively. With a slight abuse of notation, denote these permutations by $\pi$ and $\sigma$, respectively. Until the final union bound, all probabilities and expectations are conditional on $\mathcal{E}$.
    
    For every $1 \leq i \leq \ell$, let $Z_i$ be the indicator random variable for the event that $u_i u_{i+1}$ (where indices are reduced modulo $\ell$) is an absorber for $(x,c)$, and let $Z = \sum_{i=1}^{\ell} Z_i$ denote the number of absorbers of $(x,c)$. Then, for every $j \in [n] \setminus \{c\}$,
   \begin{align*}
    \mathbb{E}(Z_i \mid j(i)=j) &= \mathbb{P}(Z_i = 1 \mid j(i)=j) \geq \frac{\deg_{G_c}(x)}{n-1} \cdot \frac{\deg_{G_j}(x) - 1}{n-2} \geq \frac{\delta n (\delta n - 1)}{(n-1)(n-2)}.
   \end{align*}
  
   Since the last bound is independent of $j$, it follows by the law of total expectation that
   \begin{align} \label{eq::EZ}
       \mathbb{E}(Z) = \sum_{i=1}^{\ell} \mathbb{E}(Z_i) \geq \ell \frac{\delta n (\delta n - 1)}{(n-1)(n-2)} \geq \delta^2 n/2, 
   \end{align}
   where the last inequality holds for sufficiently large $n$ by our choice of $\varepsilon$.

   Note that $Z$ is a real valued function of $\pi$ and $\sigma$. Additionally, exchanging any two entries of $\sigma$ while keeping $\pi$ fixed changes $Z$ by at most $2$ (observe that the edges of $G_1, \ldots, G_n$ are unaffected by $\sigma$ and thus in terms of the number of absorbers of $(x,c)$ only the colours of the edges of $C$ matter). Finally, exchanging any two entries of $\pi$ while keeping $\sigma$ fixed changes $Z$ by at most $4$. Indeed, this affects only cycle edges that are incident with the two vertices being exchanged. It thus follows by Theorem~\ref{th::PermutationAzuma} applied to these permutations of $n-1$ elements that
   $$
    \mathbb{P}(Z < \delta^2 n/4) \leq \mathbb{P}(Z \leq \mathbb{E}(Z) -  \delta^2 n/4) \leq \exp (- 2 (\delta^2 n/4)^2/ (20(n-1))) \leq \exp (- \delta^4 n/160).
   $$
   Thus, without conditioning on $\mathcal{E}$, we have $\mathbb{P}(\mathcal{E} \cap \{Z < \delta^2 n/4\}) \leq \exp(-\delta^4 n/160)$. The claim now follows by a union bound over all pairs $(x, c) \in [n] \times [n]$.
\end{proof}

We can now complete the proof of Theorem~\ref{th::transversal}. Let $t = n - \ell$, let $(x_1, \ldots, x_t)$ be an arbitrary ordering of the vertices of $[n] \setminus V(C)$, and let $(c_1, \ldots, c_t)$ be an arbitrary ordering of the colours in $[n] \setminus L$. Let $(i_1, \ldots, i_t)$ be distinct indices such that $u_{i_j} u_{i_j + 1} \in E(C)$ is an absorber for the pair $(x_j, c_j)$ for every $1 \leq j \leq t$; such indices can be chosen greedily a.a.s. by Claim~\ref{cl::manyAbsorbers} since $t \leq 4 \varepsilon n + 4 < \delta^2 n/4$. The corresponding edges may be adjacent. Replacing the edge $u_{i_j} u_{i_j + 1}$ with the edges $u_{i_j} x_j$ and $x_j u_{i_j + 1}$ for every $1 \leq j \leq t$ yields a Hamilton transversal in $(G_1 \cup R_1, \ldots, G_n \cup R_n)$. The probability of failure is at most the probability that no such $C'$ exists plus $n^2 \exp(-\delta^4 n/160)$, and  is thus $o(1)$.
\end{proof}

\section{Hamilton universality of randomly perturbed sequences} \label{sec::universal}
In this section, we prove Theorem~\ref{th::universal}. Our proof builds on the arguments of~\cite{BMPS}. Very briefly, the idea is as follows. First, we prove that the random graphs $R_1, \ldots, R_n$ are such that a.a.s. $(G_1 \cup R_1, \ldots, G_n \cup R_n)$ satisfies certain favourable properties. We fix such an outcome $(H_1, \ldots, H_n) = (G_1 \cup R_1, \ldots, G_n \cup R_n)$. From now on everything is deterministic and applies to any mapping $\chi : [n] \to [n]$; fix one such $\chi$. We put aside two sets of vertices, a reservoir set $Z$ and an absorbing set $A$. The size of $A$ is fixed in advance. Let $m$ be the number of vertices of $Z$ to be left for $P_2$ and set $t=|A|+m+1$. We fix two vertices $z_1$ and $z_2$ and construct a path $z_2 P_1 z_1$ which covers all of $[n] \setminus (A \cup Z)$ as well as some of the vertices of $Z$, and whose edges are coloured $\chi(t+1), \chi(t+2), \ldots, \chi(n)$ in this order. Then, using the absorbing properties of $A$ we construct a path $z_1 P_2 z_2$ with vertex-set $([n] \setminus V(P_1)) \cup \{z_1, z_2\}$ whose edges are coloured $\chi(1), \chi(2), \ldots, \chi(t)$ in this order.

\medskip 

We start by collecting  auxiliary results. Since there are quite a few such results, we divide them between several subsections.

\subsection{Paths with prescribed colours} \label{sec::HUcolouredpaths}

The main result of this section is Lemma~\ref{hu:cover}, stated below, which allows us to construct a path with prescribed endpoints and colours that covers a given set of vertices and a given number of additional vertices. Prior to stating and proving this lemma we state and prove two results that facilitate its proof.

\begin{lemma}\label{hu:reservoir}
Let $0 < \delta, \rho < 1$ be constants, let $G_1, \ldots, G_n$ be graphs with common vertex-set $[n]$ and minimum degree $\delta(G_i) \geq \delta n$ for every $i \in [n]$, and let $\rho n \leq s\leq n$ be an integer. Then, for sufficiently large $n$, there exists a set $Z \subseteq [n]$ of size $|Z| = s$ such that $\deg_{G_i}(v,Z) \geq \delta s/2$ for every vertex $v \in [n]$ and every colour $i \in [n]$.
\end{lemma}

\begin{proof}
Choose $Z$ uniformly at random among all subsets of $[n]$ of size $s$. For a fixed vertex $v$ and a fixed colour $i$, the random variable $\deg_{G_i}(v,Z)$ is hypergeometric with expectation at least $\delta s$. It then follows by Theorem~\ref{th::HypergeometricChernoff} that 
$$
\mathbb P(\deg_{G_i}(v,Z) < \delta s/2) \leq \exp(- \delta s/8).
$$
The assertion of the lemma thus follows by a union bound over the $n^2$ choices of $v$ and $i$.
\end{proof}

Prior to stating our next result, we introduce some additional terminology. Let $h$ be a positive integer and let $G_1, \ldots, G_n$ be graphs with common vertex-set $[n]$. The sequence $(G_1, \ldots, G_n)$ is said to be \emph{$h$-joined} if $E_{G_i}(X,Y) \neq \varnothing$ for every $i \in [n]$ and every two disjoint sets $X, Y \subseteq [n]$, each of size $h$. A path $(v_0, v_1, \ldots, v_r)$ is said to \emph{follow} a sequence of colours $(c_1, \ldots, c_r) \in [n]^r$ if $v_{i-1} v_i \in E(G_{c_i})$ holds for every $i \in [r]$. Let $P = (v_0, v_1, \ldots, v_r)$ be a path which follows $(c_1, \ldots, c_r)$. Although $G_1, \ldots, G_n$ are undirected graphs, we will sometimes view $P$ as being oriented from $v_0$ to $v_r$ and will refer to $v_0$ as its first vertex and to $v_r$ as its last vertex.

\begin{lemma} \label{hu:shortpaths}
Let $(G_1, \ldots, G_n)$ be a sequence of graphs with common vertex-set $[n]$. Suppose that $(G_1, \ldots, G_n)$ is $h$-joined. Then, the following hold.
\begin{enumerate}
\item[\emph{(a)}] Let $U \subseteq [n]$ be a set, let $x, y \in [n] \setminus U$ be distinct vertices, and let $i, j, k \in [n]$ be colours. If $\deg_{G_i}(x, U) \geq 2h$ and $\deg_{G_k}(y, U) \geq 2h$, then there are two vertices $u_1, u_2 \in U$ such that $(x, u_1, u_2, y)$ is a path that follows $(i,j,k)$.

\item[\emph{(b)}] Let $B_0, B_1, \ldots, B_r$ be pairwise disjoint subsets of $[n]$, each of size at least $2h$. Then, for every sequence of colours $(c_1, \ldots, c_r) \in [n]^r$, there exists a path $(v_0, v_1, \ldots, v_r)$ that follows $(c_1, \ldots, c_r)$ with $v_i \in B_i$ for every $0 \leq i \leq r$.
\end{enumerate}
\end{lemma}

\begin{proof}
Starting with (a), let $U_1$ be an arbitrary subset of $N_{G_i}(x) \cap U$ of size $h$, and let $U_2$ be an arbitrary subset of $(N_{G_k}(y) \cap U) \setminus U_1$ of size $h$; such sets $U_1$ and $U_2$ exist by the premise of the lemma. Since $(G_1, \ldots, G_n)$ is $h$-joined, it follows that there exist vertices $u_1 \in U_1$ and $u_2 \in U_2$ such that $u_1 u_2 \in E(G_j)$. The path $(x, u_1, u_2, y)$ then follows $(i,j,k)$.   

Next, we prove (b). For every $0 \leq j \leq r$, let $S_j$ be the set of
vertices $v \in B_j$ for which there exists a path $(v_0, v_1, \ldots, v_j)$ ending at $v_j=v$ that follows $(c_1, \ldots, c_j)$ with $v_i \in B_i$ for every $0 \leq i \leq j$. It suffices to prove that $S_r \neq \varnothing$; in order to do so, we will prove by induction on $j$ that $|S_j| \geq h$ for every $0 \leq j \leq r$. This clearly holds for $j=0$ since $S_0 = B_0$. Suppose that $|S_j| \geq h$ for some $0 \leq j < r$. By definition, $E_{G_{c_{j+1}}}(S_j, B_{j+1} \setminus S_{j+1}) = \varnothing$. Since $(G_1, \ldots, G_n)$ is $h$-joined, it follows that $|B_{j+1} \setminus S_{j+1}| < h$ and thus $|S_{j+1}| \geq h$ as required.  
\end{proof}

We are now in a position to prove the main result of this section which reads as follows.

\begin{lemma} \label{hu:cover}
Let $(G_1, \ldots, G_n)$ be an $h$-joined sequence of graphs with common vertex-set $[n]$. Let $W$ and $Z$ be disjoint subsets of $[n]$, and let $x, y \in [n] \setminus (W \cup Z)$ be distinct vertices. Let $b$ be an integer satisfying $b \geq 12 \sqrt{hn}$ as well as $\deg_{G_i}(v,Z) \geq b + 2h$ for every vertex $v \in [n]$ and every colour $i \in [n]$. Then, for every sequence $(c_1, \ldots, c_r)$ of $r := |W| + b + 1$ colours, there exists a path $(x, u_1, \ldots, u_{r-1}, y)$ which follows $(c_1, \ldots, c_r)$ such that $W \subseteq \{u_1, \ldots, u_{r-1}\} \subseteq W \cup Z$.
\end{lemma}

\begin{proof}
Let $\ell = \lceil \sqrt{n/h} \rceil$, let $s = \max \left\{0, \lfloor |W|/\ell \rfloor - 2h + 1 \right \}$, and let $q = |W| - s \ell$. Set $m = b - 2 - 2 (s+q)$. Observe that $s \leq n/\ell$ and $0 \leq q < 2 h \ell$. We partition the required path into subpaths  
$$
x Q_1 P_1 \ldots Q_s P_s Q_{s+1} x_1 \ldots Q_{s+q} x_q P Q_{s+q+1} y
$$ 
with the corresponding segments omitted if $s=0$ or $q=0$, such that all of the following properties are satisfied.
\begin{enumerate}
    \item [(i)] the length of each $P_i$ is $\ell - 1$ and the length of $P$ is $m$;

    \item [(ii)] the length of each $Q_i$ is $3$;

    \item [(iii)] $W = V(P_1) \cup \ldots \cup V(P_s) \cup \{x_1, \ldots, x_q\}$;

    \item [(iv)] $V(Q_1) \cup \ldots \cup V(Q_{s+q+1}) \cup V(P) \subseteq W \cup Z \cup \{x,y\}$.
\end{enumerate}
Since $2(s+q) \leq 2n/\ell + 4h\ell \leq 6\sqrt{hn}+4h \leq 10\sqrt{hn}$, it follows that $m>0$. The total length of the path is $s(\ell-1)+3(s+q+1)+m=|W|+b+1$. Note that even though the vertices of the subpaths have not yet been chosen, this partition determines the colour sequence each subpath should follow. Having assigned every subpath its colour sequence, we begin by constructing $P_i$ for every $i \in [s]$. Suppose we have already constructed $P_1, \ldots, P_{i-1}$ for some $i \in [s]$ and now wish to construct $P_i$; we assume that Property (i) holds for $P_1, \ldots, P_{i-1}$ and that $V(P_1) \cup \ldots \cup V(P_{i-1}) \subseteq W$. Let $W_i = W \setminus (V(P_1) \cup \ldots \cup V(P_{i-1}))$. Let $B_1, \ldots, B_{\ell}$ be pairwise disjoint subsets of $W_i$, each of size $2h$; such sets exist since $s>0$ implies $q=(2h-1)\ell+(|W|\bmod\ell)$ and thus $|W_i|=(s-i+1)\ell+q\geq 2h\ell$. The required path $P_i$ then exists by Lemma~\ref{hu:shortpaths}(b). Let $(x_1, \ldots, x_q)$ be an arbitrary enumeration of the vertices of $W \setminus (V(P_1) \cup \ldots \cup V(P_s))$; this ensures Property (iii).

Next, we construct $Q_i$ for every $i \in [s+q]$. Set $x_0=x$. Let $u$ be the first vertex of $Q_i$ and let $v$ be the last vertex of $Q_i$. If $s=0$, these are $x_{i-1}$ and $x_i$. If $s>0$, then for $i=1$, these are $x$ and the first vertex of $P_1$, for every $2 \leq i \leq s$ these are the last vertex of $P_{i-1}$ and the first vertex of $P_i$, for $i = s+1$, these are the last vertex of $P_s$ and $x_1$, and for every $s+2 \leq i \leq s+q$ these are $x_{i-s-1}$ and $x_{i-s}$. Suppose we have already constructed $Q_1, \ldots, Q_{i-1}$ for some $i \in [s+q]$ and now wish to construct $Q_i$; we assume that properties (ii) and (iv) hold for $Q_1, \ldots, Q_{i-1}$. Let $u$ and $v$ be the designated first and last vertices of $Q_i$ as indicated above, and let $Z_i = Z \setminus (V(Q_1) \cup \ldots \cup V(Q_{i-1}))$. It follows by properties (ii)--(iv) and by the premise of the lemma that
\begin{align} \label{eq::LengthOfPath}
\deg_{G_j}(z, Z_i) &\geq \deg_{G_j}(z, Z) - \sum_{k=1}^{i-1} |Z \cap V(Q_k)| \geq b + 2h - 2 (s+q) \geq m + 2h \geq 2h
\end{align}

holds for every vertex $z \in [n]$ and every colour $j \in [n]$. The existence of $Q_i$ then follows by Lemma~\ref{hu:shortpaths}(a). 

Having constructed $Q_1, \ldots, Q_{s+q}$, we proceed to construct $P$. The role of $P$ is to ensure that the entire path covers precisely $2(s+q+1)+m=b$ vertices of $Z$. Starting with $w_0=x_q$ (if $s > 0$ and $q=0$, then $w_0$ is the last vertex of $P_s$) we prolong $P$ greedily until precisely $m$ vertices are added. Suppose that we are in the process of constructing $P$ and thus far it consists of the vertices $w_0, w_1, \ldots, w_k$ for some $0 \leq k \leq m$. Let $Z' = Z \setminus (V(Q_1) \cup \ldots \cup V(Q_{s+q}) \cup \{w_1, \ldots, w_k\})$. It follows by the definition of $m$ and by the premise of the lemma that $\deg_{G_i}(v, Z') \geq b+2h-2(s+q)-k=m+2+2h-k$ for every vertex $v \in [n]$ and every colour $i \in [n]$. Hence, if $k<m$, we can prolong $P$ inside $Z$ using the required colour.  

Finally, for $k=m$ both $w_m$ and $y$ have at least $2h+2$ neighbours in $Z'$ in every colour, so we can construct $Q_{s+q+1}$ to connect the last vertex of $P$ to $y$ using two additional vertices of $Z$; this is done using Lemma~\ref{hu:shortpaths}(a), similarly to the construction of $Q_1, \ldots, Q_{s+q}$. 
\end{proof}

\subsection{Sequences of random graphs} \label{sec::HUrandonSequence}

\begin{lemma}\label{hu:joined}
For every constant $\gamma > 0$ there exists a constant $K$ such that the following holds. Let $h = \lceil \gamma n \rceil$, and let $R_1, \ldots, R_n$ be independent samples of $\mathbb G(n,p)$, where $p \geq K/n$. Then, a.a.s. $(R_1,\ldots,R_n)$ is $h$-joined.
\end{lemma}

\begin{proof}
For every colour $i \in [n]$ and any pair of disjoint sets $X, Y \subseteq [n]$, each of size $h$, it holds that $\mathbb{P}(E_{R_i}(X,Y) = \varnothing) = (1-p)^{h^2} \leq \exp \left(- K \gamma^2 n \right)$. A union bound over every $i \in [n]$ and every relevant pair of subsets then shows that the probability that $(R_1,\ldots,R_n)$ is not $h$-joined is at most $n 4^n \exp \left(- K \gamma^2 n \right) = o(1)$, where the equality holds for sufficiently large $K := K(\gamma)$. 
\end{proof}

The next lemma embeds a fixed coloured graph with some vertex images prescribed. It allows us to choose both the colours and the prescribed images after the random graphs have been exposed.

\begin{lemma}\label{hu:forest}
Let $0 < \delta < 1$ be a constant, let $F$ be a graph of fixed order, and let $L \subseteq V(F)$ be a set of distinguished vertices, called \emph{roots}. Let $D$ and $Q$ be spanning edge-disjoint subgraphs of $F$ such that $D$ is a forest with at most one root in each connected component, $Q$ is a forest having no edge which is incident to a root, and $E(D) \cup E(Q) = E(F)$. Then, there exists a constant $K := K(\delta,F)$ such that the following holds. Let $G_1, \ldots, G_n$ be graphs with common vertex-set $[n]$ and minimum degree $\delta(G_i) \geq \delta n$ for every $i \in [n]$, and let $R_1, \ldots, R_n$ be independent samples of $\mathbb G(n,p)$, where $p \geq K/n$. Then, a.a.s., for every mapping $\psi : E(F) \to [n]$, injection $f : L \to [n]$, and set $U \subseteq [n]$ of size $|U| \leq \delta n/4$, there exists an injection $\varphi : V(F) \to [n]$ extending $f$ such that $\varphi(V(F) \setminus L) \cap U = \varnothing$ and 
$$
 \varphi(u) \varphi(v) \in
 \begin{cases}
 E(G_{\psi(e)}) & \text{whenever  } \; e = uv \in E(D),\\
 E(R_{\psi(e)}) & \text{whenever  } \; e = uv \in E(Q) .
 \end{cases}
$$
\end{lemma}

\begin{proof}
We may assume that $K \geq 1$ and, by monotonicity, we may assume that $p = K/n$. Fix $\psi$, $f$, and $U$ as per the premise of the lemma, let 
$T = V(F) \setminus L$, let $t = |T|$, and let $r = e(Q)$. Root each component of $D$ at its unique root if it has one, and arbitrarily otherwise. When extending $f$ to $\varphi$ we always embed a parent before its children. Consequently, any vertex we wish to embed has at most one previously embedded neighbour in $D$, and thus at least $\delta n - |U| - |V(F)| \geq \delta n/2$ choices for its image. This yields at least $(\delta n/2)^t$ candidate embeddings $\varphi : V(F) \to [n]$ such that $\varphi(V(F) \setminus L) \cap U = \varnothing$ and $\varphi(u) \varphi(v) \in E(G_{\psi(e)}) \textrm{ for every } e = uv \in E(D)$; let $\Phi$ denote the family of all such embeddings. If $r=0$, then we are done. Otherwise, it remains to prove that at least one of these candidate embeddings satisfies $\varphi(u) \varphi(v) \in E(R_{\psi(e)}) \textrm{ for every } e = uv \in E(Q)$. 

For every candidate embedding $\varphi$, set $I_\varphi = \{(\varphi(u) \varphi(v), \psi(uv)) : uv \in E(Q)\}$. Since $\varphi$ is injective, distinct edges have distinct images and thus $|I_\varphi|=r$, even if colours repeat. In the indexed family $(I_\varphi)_{\varphi \in \Phi}$, repeated sets are counted with their multiplicities. For every $e \in \binom{[n]}{2}$ and every colour $i \in [n]$ let $X_{e,i}$ be the indicator random variable for the event $e \in E(R_i)$; note that all of these indicators are mutually independent. For every $\varphi \in \Phi$, let $Y_{\varphi} = \prod_{(e,i) \in I_\varphi} X_{e,i}$, and let $X = \sum_{\varphi \in \Phi} Y_{\varphi}$. Then,
\begin{equation} \label{eq::mu}
  \mu := \mathbb{E}(X) \geq (\delta/2)^t K^r n^{t-r}.  
\end{equation}
With the aim of applying Janson's inequality (Theorem~\ref{th::Janson}) to $X$, we wish to upper bound $\overline\Delta := \sum_{(\varphi, \varphi') \in \Phi^2 : I_{\varphi} \cap I_{\varphi'} \neq \varnothing} {\mathbb E}(Y_{\varphi} Y_{\varphi'})$. For every $j \in [r]$, let $N_j = |\{(\varphi, \varphi') \in \Phi^2 : |I_{\varphi} \cap I_{\varphi'}| = j\}|$. Using this notation, we obtain 
\begin{equation} \label{eq::Nj}
    \overline\Delta = \sum_{j=1}^r N_j p^{2r-j}.
\end{equation}

The next claim provides an upper bound on $N_j$.

\begin{claim} \label{cl::Nj}
   For every $j \in [r]$ it holds that $N_j \leq \binom{r}{j} t! n^{2t - j - 1}$. 
\end{claim}

\begin{proof}
Fix the first candidate embedding $\varphi \in \Phi$. If $\varphi' \in \Phi$ is such that $|I_{\varphi} \cap I_{\varphi'}| = j$, then there exists a set $J \subseteq E(Q)$ of size $j$ such that $(\varphi'(u) \varphi'(v), \psi(uv)) \in I_{\varphi}$ holds for every edge $uv \in J$; fix such a set $J$. Let $V_J$ denote the set of endpoints of all edges in $J$, and let $H_J = (V_J, J)$. Observe that $H_J$ is a forest with $j$ edges and thus $|V_J| \geq j+1$. Note that $\varphi'(V_J) \subseteq \varphi(T)$. Indeed, if $xy \in J$, then there exists an edge $uv \in E(Q)$ such that $\{\varphi'(x), \varphi'(y)\} = \{\varphi(u), \varphi(v)\}$. Since no edge of $Q$ is incident with a vertex of $L$, it follows that $u, v \in T$. Since $|\varphi(T)| = t$, it then follows that there are at most $t!$ choices for the restriction of $\varphi'$ to $V_J$. For the remaining $t - |V_J|$ vertices of $T$ there are at most $n^{t - |V_J|} \leq n^{t - j - 1}$ choices. Summing over the choices of $\varphi \in \Phi$ and $J \subseteq E(Q)$ yields
$$
N_j \leq |\Phi| \sum_{J \subseteq E(Q) : |J| = j} t! \; n^{t - j - 1} \leq n^t \binom{r}{j} t! \; n^{t - j - 1} = \binom{r}{j} t! \; n^{2t - j - 1}
$$
as claimed.
\end{proof}

Using~\eqref{eq::Nj} and Claim~\ref{cl::Nj} we obtain
\begin{equation} \label{eq::Delta}
\overline\Delta \leq t! \sum_{j=1}^r \binom{r}{j} n^{2t - j - 1} (K/n)^{2r-j} = t! n^{2t - 2r - 1} \sum_{j=1}^r \binom{r}{j} K^{2r-j} \leq C K^{2r - 1} n^{2t - 2r - 1},
\end{equation}
where $C = t!(2^r-1)$ is a constant, independent of $K$ and $n$; in the last inequality we used the fact that $j \geq 1$ and $K \geq 1$. Combining~\eqref{eq::mu} and~\eqref{eq::Delta} yields
$$
\frac{\mu^2}{2 \overline\Delta} \geq \frac{(\delta/2)^{2t} K^{2r} n^{2t-2r}}{2 C K^{2r - 1} n^{2t - 2r - 1}} = c K n,
$$
where $c > 0$ is a constant, independent of $K$ and $n$. Janson's inequality (Theorem~\ref{th::Janson}) then yields $\mathbb P(X=0) \leq \exp(- \mu^2/(2\overline\Delta)) \leq \exp(- c K n)$. There are at most $2^n n^{|E(F)|+|L|}$ choices of $U, \psi$ and $f$. A union bound
over these choices completes the proof for sufficiently large $K$.
\end{proof}

\subsection{Absorbing paths} \label{sec::HUabsorbingpaths}

We use the absorption scheme of Bowtell, Morris, Pehova, and Staden~\cite{BMPS}. The first result we state in this section is Lemma 5.1 from that paper. 
\begin{lemma} \label{lem::BMPS}
    For every $\beta \in (0,1)$ and sufficiently large integer $m$ for which $\beta m$ is an integer as well, there exists a bipartite graph $B$ with vertex classes $X$ and $Y \dot{\cup} Z$ such that $|X| = 3m$, $|Y| = 2m$, $|Z| = m + \beta m$, $2 \leq \delta(B) \leq \Delta(B) \leq 40$, and the following holds. For every subset $Z_{\rm del} \subseteq Z$ of size $|Z_{\rm del}| = \beta m$, there exists a perfect matching in $B[X, Y \cup (Z \setminus Z_{\rm del})]$. 
\end{lemma}

The local construction below modifies the absorbing gadget presented in~\cite{BMPS} by using a path of length 3 between successive choices of a middle vertex. This allows us to embed its edges using the two forests of Lemma~\ref{hu:forest}.

\begin{lemma}\label{hu:choice}
For every constant $0 < \delta < 1/2$ there exists a constant $K$ such that the following holds. Let $G_1, \ldots, G_n$ be graphs with common vertex-set $[n]$ and minimum degree $\delta(G_i) \geq \delta n$ for every $i \in [n]$. Let $R_1, \ldots, R_n$ be independent samples of $\mathbb G(n,p)$, where $p \geq K/n$. Then, a.a.s. for every integer $2 \leq d \leq 40$, every set $L' \subseteq [n]$ of size $d$, every set $U \subseteq [n]$ of size at most $\delta n/4$, and every sequence of $5d-3$ colours, there exist a set $S \subseteq [n] \setminus (U \cup L')$ of size $5d-3$ and distinct vertices $u,v \in S$ such that for every $x \in L'$ there exists a $(u,v)$-path in $(G_1 \cup R_1, \ldots, G_n \cup R_n)$ which follows the prescribed colour sequence, and its vertex-set is $S \cup \{x\}$.
\end{lemma}

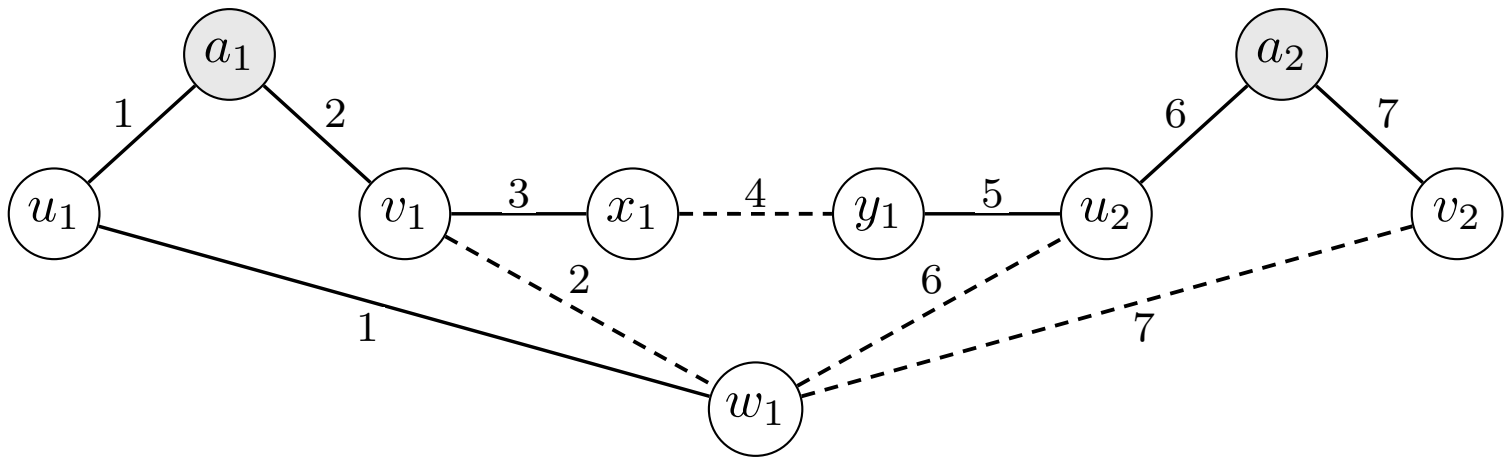
\begin{figure}[htbp]
\centering
\begin{tikzpicture}[x=1.16cm,y=.85cm,
 vertex/.style={circle,draw,fill=white,inner sep=1.7pt,minimum size=6mm,font=\small},
 root/.style={vertex,fill=black!9},
 de/.style={line width=.65pt},
 re/.style={dash pattern=on 2.6pt off 1.9pt,line width=.72pt},
 elabel/.style={font=\scriptsize,fill=white,inner sep=1pt}]
 \node[vertex] (u1) at (0,0) {$u_1$};
 \node[vertex] (v1) at (2,0) {$v_1$};
 \node[vertex] (x1) at (3.3,0) {$x_1$};
 \node[vertex] (y1) at (4.7,0) {$y_1$};
 \node[vertex] (u2) at (6,0) {$u_2$};
 \node[vertex] (v2) at (8,0) {$v_2$};
 \node[root] (a1) at (1,1.24) {$a_1$};
 \node[root] (a2) at (7,1.24) {$a_2$};
 \node[vertex] (w1) at (4,-1.52) {$w_1$};
 \draw[de] (u1)--node[elabel,above left] {$1$}(a1);
 \draw[de] (a1)--node[elabel,above right] {$2$}(v1);
 \draw[de] (u2)--node[elabel,above left] {$6$}(a2);
 \draw[de] (a2)--node[elabel,above right] {$7$}(v2);
 \draw[de] (v1)--node[elabel,above] {$3$}(x1);
 \draw[re] (x1)--node[elabel,above] {$4$}(y1);
 \draw[de] (y1)--node[elabel,above] {$5$}(u2);
 \draw[de] (u1)--node[elabel,pos=.47,below left] {$1$}(w1);
 \draw[re] (v1)--node[elabel,pos=.43,above right] {$2$}(w1);
 \draw[re] (w1)--node[elabel,pos=.57,above left] {$6$}(u2);
 \draw[re] (w1)--node[elabel,pos=.53,below right] {$7$}(v2);
\end{tikzpicture}
\caption{The auxiliary graph $F_2$. Solid edges belong to $D$ and
dashed edges to $Q$. The label $i$ denotes the colour $c_i$. The two
paths are $P_1 = u_1 a_1 v_1 x_1 y_1 u_2 w_1 v_2$ and
$P_2 = u_1 w_1 v_1 x_1 y_1 u_2 a_2 v_2$.}
\label{hu:figure}
\end{figure}

\begin{proof}
Fix an integer $2 \leq d \leq 40$. We start by constructing an absorbing gadget, namely an auxiliary edge-coloured graph $F := F_d$. Set $V(F) = L \cup T$, where $L = \{a_1, \ldots, a_d\}$ and $T = \{u_j, v_j : j \in [d] \} \cup \{w_j, x_j, y_j : j \in [d-1]\}$; the elements of $L$ are referred to as roots. For every $k \in [d]$, let
$$
 (z_1^{(k)}, \ldots, z_d^{(k)}) = (w_1, \ldots, w_{k-1}, a_k, w_k, \ldots, w_{d-1}).
$$
For every $j \in [d]$ let $Q_j^{(k)} = (u_j, z_j^{(k)}, v_j)$. For every $j \in [d-1]$ let $S_j = (v_j,x_j, y_j, u_{j+1})$. Let $P_k = Q_1^{(k)} S_1 \ldots Q_{d-1}^{(k)} S_{d-1} Q_d^{(k)}$. Note that $P_k$ is a $(u_1,v_d)$-path with vertex-set $T \cup \{a_k\}$. Let $F_d = \bigcup_{k=1}^d P_k$.

Given the prescribed colour sequence $(c_1, \ldots, c_{5d-3})$, colour the $i$th edge of each path $P_k$ (starting from $u_1$) with the colour $c_i$. Observe that this defines a mapping $\psi : E(F) \to [n]$, that is, each edge of $F$ is assigned precisely one colour from $[n]$. Indeed, the edges of $Q_j^{(k)}$ occupy positions $5j-4$ and $5j-3$, and those of $S_j$ occupy positions $5j-2$ through $5j$. Since the pairs $\{u_j,v_j\}$ are disjoint, every common edge occupies the same position in all paths containing it. 

Let $D$ be the spanning subgraph of $F$ with edge-set
$$
 \{a_j u_j,\ a_j v_j : j \in [d] \} \cup
 \{u_j w_j,\ v_j x_j,\ y_j u_{j+1} : j \in [d-1] \},
$$
and let $Q$ be the spanning subgraph of $F$ with edge-set $E(F) \setminus E(D)$. Each connected component of $D$ is obtained by attaching vertices of degree 1 to $u_ja_jv_j$ for some $j \in [d]$, and is thus a tree with exactly one root. Apart from isolated
vertices, $Q$ consists of the matching $\{x_j y_j : j \in [d-1]\}$, and the path $(v_1, w_1, v_2, \ldots, w_{d-1}, v_d)$ with a leaf $u_{j+1}$ attached to each $w_j$. Therefore, $Q$ is a forest in which all roots are isolated.
Figure~\ref{hu:figure} depicts $F_2 = P_1 \cup P_2$.

For sufficiently large $K$, the conclusion of Lemma~\ref{hu:forest} holds a.a.s.\ simultaneously for all $39$ possible values of $d$. Let $L' = \{\ell_1, \ldots, \ell_d\}$ be an arbitrary subset of $[n]$ and apply Lemma~\ref{hu:forest} with $f : L \to [n]$ defined by $f(a_j) = \ell_j$ for every $j \in [d]$, the colouring $\psi$, and $U$. We obtain an injection $\varphi : V(F) \to [n]$ which extends $f$ and satisfies $\varphi(T) \cap U = \varnothing$. Moreover, every edge of colour $i$ is mapped into $G_i$ if it belongs to $D$ and into $R_i$ if it belongs to $Q$.

Set $S = \varphi(T)$, $u = \varphi(u_1)$, and $v = \varphi(v_d)$. Since $\varphi$ is injective, it follows that $|S| = 5d - 3$, $S \cap L' = \varnothing$, and $u \neq v$. Fix any $k \in [d]$ and set $x = \ell_k$. Then, the $(u,v)$-path $\varphi(P_k)$ follows the prescribed colour sequence in $(G_1 \cup R_1, \ldots, G_n \cup R_n)$ and its vertex-set is 
$\varphi(T \cup \{a_k\}) = S \cup \{x\}$.
\end{proof}

\begin{lemma} \label{hu:absorb}
Let $0 < \delta < 1/2$ and $\beta \in (0,1) \cap \mathbb{Q}$ be constants, and let $\omega(1) = m \leq \delta n/4000$ be an integer for which $b := \beta m$ is an integer as well. Then, there exist a constant $K := K(\delta)$ and an integer $a := a(m,b) \leq 600m$ such that the following holds. Let $G_1, \ldots, G_n$ be graphs with common vertex-set $[n]$ and minimum degree $\delta(G_i) \geq \delta n$ for every $i \in [n]$. Let $R_1, \ldots, R_n$ be independent samples of $\mathbb G(n,p)$, where $p \geq K/n$. Then, a.a.s. for every set $Z \subseteq [n]$ of size $m+b$, every pair of distinct vertices $z_1, z_2 \in [n] \setminus Z$, and every sequence of $t := a + m + 1$ colours, there exists a set $A \subseteq [n] \setminus (Z \cup \{z_1, z_2\})$ of size $a$ such that for every set $Z' \subseteq Z$ of size $m$, there exists a $(z_1, z_2)$-path in $(G_1 \cup R_1, \ldots, G_n \cup R_n)$ which follows the prescribed colour sequence, and its vertex-set is $A \cup Z' \cup \{z_1, z_2\}$.
\end{lemma}

\begin{proof}
Let $B$ be a bipartite graph as in Lemma~\ref{lem::BMPS}, with vertex classes
$X$ and $Y_0 \cup Z_0$. Set $s = 3m$ and let $X = \{x_1, \ldots, x_s\}$.
For every $i \in [s]$, let $d_i = \deg_B(x_i)$ and let 
$\ell_i = 5d_i - 3$. Set
$$
 a=2m+\sum_{i=1}^s\ell_i+2(s+1)=5e(B)-m+2.
$$
Since $e(B) \leq \Delta(B) |X| \leq 40 s = 120 m$ and $m \geq 2$, it follows that $a \leq 599 m + 2 \leq 600m$.

Let $h_0 = \lceil \delta n/8 \rceil$ and set $H_i = G_i \cup R_i$ for every
$i \in [n]$. By Lemmas~\ref{hu:joined} and~\ref{hu:choice}, for sufficiently large $K=K(\delta)$, a.a.s.\ $(H_1, \ldots, H_n)$ is $h_0$-joined and satisfies the conclusion of Lemma~\ref{hu:choice}; fix such an outcome.

Fix a set $Z$, vertices $z_1$ and $z_2$, and a colour sequence $(c_1,\ldots,c_t)$ as in the premise of the lemma. Using arbitrary bijections, map $Z_0$ to $Z$ and $Y_0$ to an arbitrary set $Y \subseteq [n] \setminus (Z \cup \{z_1, z_2\})$ of size $2m$.

We partition the required $(z_1,z_2)$-path into subpaths
\begin{equation} \label{eq::ConnectPathsInOrder}
  z_1 Q_1 P_1 Q_2 P_2 \cdots Q_s P_s Q_{s+1} z_2
\end{equation}
such that the length of $P_i$ is $\ell_i$ for every $i \in [s]$ and the length of  $Q_i$ is $3$ for every $i \in [s+1]$. Since
$$
 \sum_{i=1}^s \ell_i + 3 (s+1) = a + m + 1 = t,
$$
we may split the colour sequence $(c_1, \ldots, c_t)$ into consecutive blocks
$\tau_1, \sigma_1, \ldots, \tau_s, \sigma_s, \tau_{s+1}$ of the corresponding
lengths. That is, each $P_i$ should follow $\sigma_i$ and each $Q_i$ should
follow $\tau_i$.

We begin by constructing candidates for $P_i$ for every $i \in [s]$. That is, for every $i \in [s]$ and every $y \in N_B(x_i)$ we construct a path $P_{i,y}$; for every $y \in N_B(x_i)$ these paths have the same endpoints and $S_i := V(P_{i,y}) \setminus \{y\}$ is the same set. Suppose that, for some $i \in [s]$, we have already constructed $P_{j,y}$ for every $1 \leq j < i$ and every $y \in N_B(x_j)$ and now wish to construct $P_{i,y}$ for every $y \in N_B(x_i)$. Apply Lemma~\ref{hu:choice} with $d = d_i$, $L' = N_B(x_i)$, the sequence $\sigma_i$, and the forbidden set
$$
 U_i := Y \cup Z \cup \{z_1, z_2\} \cup \bigcup_{j=1}^{i-1} S_j.
$$
This is possible since $2 \leq d_i \leq 40$ and
$|U_i| \leq a + m + b + 2 < \delta n/4$, where the last inequality holds since
$b < m$, $a \leq 600 m$, and $m \leq \delta n/4000$. We obtain a set
$S_i\subseteq[n]\setminus U_i$ of size $\ell_i$ and distinct vertices
$u_i,v_i\in S_i$ such that, for every $y \in N_B(x_i)$, there exists a
$(u_i,v_i)$-path $P_{i,y}$ which follows $\sigma_i$ and its vertex-set is
$V(P_{i,y}) = S_i \cup \{y\}$.

Since the endpoints $u_i$ and $v_i$ of $P_{i,y}$ are independent of the choice
of $y$, we can now construct $Q_1, \ldots, Q_{s+1}$.
Set $v_0 = z_1$ and $u_{s+1} = z_2$. For every $i \in [s+1]$ we construct $Q_i$ to be a
$(v_{i-1}, u_i)$-path following $\tau_i$; we denote the set
of its two internal vertices by $C_i$. Suppose that, for some $i \in [s+1]$, we have constructed $Q_1, \ldots, Q_{i-1}$ and now wish to construct $Q_i$. Let
$$
 W_i = [n] \setminus \left(Y \cup Z \cup \{z_1,z_2\}
       \cup \bigcup_{j=1}^s S_j \cup \bigcup_{j=1}^{i-1} C_j\right).
$$
Since $\left|[n] \setminus W_i \right| \leq a + m + b + 2 < \delta n/4$, it follows that $\deg_{H_j}(v,W_i) \geq 3 \delta n/4 \geq 2h_0$ holds for every vertex $v \in [n]$ and every colour $j \in [n]$. Lemma~\ref{hu:shortpaths}(a) then yields the required path $Q_i$ such that $C_i \subseteq W_i$.

Set
$$
 A = Y \cup \bigcup_{i=1}^s S_i \cup \bigcup_{i=1}^{s+1} C_i.
$$
By construction, the sets in the union defining $A$ are pairwise disjoint and do not intersect $Z \cup \{z_1, z_2\}$. Therefore, $|A| = 2m + \sum_{i=1}^s \ell_i + 2 (s+1) = a$.

Finally, let $Z'\subseteq Z$ be an arbitrary set of size $m$. Since
$|Z \setminus Z'| = b = \beta m$, Lemma~\ref{lem::BMPS} applied with $Z_{\rm del} = Z \setminus Z'$ as the set to be deleted yields a perfect matching $M = \{x_i y_i : i \in [s]\}$ of $B[X, Y \cup Z']$. For every $i \in [s]$ set $P_i = P_{i,y_i}$. Since $(y_1, \ldots, y_s)$ is an enumeration of $Y \cup Z'$, the paths $P_1, \ldots, P_s$ are pairwise
vertex-disjoint and the union of their vertex sets is precisely
$Y \cup Z' \cup \bigcup_{i=1}^s S_i$. Joining them in order via 
$Q_1, \ldots, Q_{s+1}$ as indicated in~\eqref{eq::ConnectPathsInOrder} yields a $(z_1,z_2)$-path which follows $(c_1,\ldots,c_t)$ and whose vertex-set is $A \cup Z' \cup \{z_1,z_2\}$.
\end{proof}

\subsection{Proof of Theorem~\ref{th::universal}} \label{sec::proof}

Having gathered all of the required tools, we are now in a position to prove Theorem~\ref{th::universal}.

\begin{proof}
Set $r = \lceil 16/\delta \rceil$ and let $\beta = 1/r$. Set $\alpha = \delta/(4000r)$, $\gamma = (\alpha/20)^2$, $b = \lfloor \alpha n \rfloor$, $m = r b$, and $h = \lceil \gamma n \rceil$. It then follows that $m \leq \delta n/4000$ and $b = \beta m$. Moreover, it is straightforward to verify that $12 \sqrt{hn} \leq b$ and $b + 2h \leq \delta (m+b)/2$ both hold for sufficiently large $n$.


Let $K_1 := K_1(\gamma)$ be the constant whose existence is ensured by Lemma~\ref{hu:joined} and let $K_2 := K_2(\delta)$ be the constant whose existence is ensured by Lemma~\ref{hu:absorb}. Let $K = \max \{K_1, K_2\}$ and note that $K$ is a function of $\delta$. The sequence $(G_1 \cup R_1, \ldots, G_n \cup R_n)$ is a.a.s. $h$-joined by Lemma~\ref{hu:joined} and a.a.s. it satisfies the conclusion of Lemma~\ref{hu:absorb}. Fix an arbitrary joint outcome $(H_1, \ldots, H_n) = (G_1 \cup R_1, \ldots, G_n \cup R_n)$ satisfying both of the aforementioned properties. Setting  $s = m+b$, it follows by Lemma~\ref{hu:reservoir} with $\rho=(r+1)\alpha/2$ that there exists a set $Z \subseteq [n]$ of size $s$ such that $\deg_{H_i}(v, Z) \geq \deg_{G_i}(v, Z) \geq \delta s/2 \geq b + 2h$ holds for every vertex $v \in [n]$ and every colour $i \in [n]$. Let $z_1$ and $z_2$ be two arbitrary distinct vertices in $[n] \setminus 
Z$.

Let $a \leq 600 m$ be an integer as per Lemma~\ref{hu:absorb}, and set $t = a + m + 1$; note that $t < n$. Fix an arbitrary mapping $\chi : [n] \to [n]$. Applying Lemma~\ref{hu:absorb} with the set $Z$, the vertices $z_1$ and $z_2$, and the colour sequence $(\chi(1), \ldots, \chi(t))$, yields the set $A$ as per that lemma. Set $W = [n] \setminus (A \cup Z \cup \{z_1,z_2\})$. Since $n - t = |W| + b + 1$, Lemma~\ref{hu:cover} yields a $(z_2, z_1)$-path $P_1$ which follows $(\chi(t+1), \ldots, \chi(n))$ and covers $W$ and precisely $b$ vertices of $Z$. Let $Z' = Z \setminus V(P_1)$; note that $|Z'| = m$. The absorbing property of $A$, as stated in Lemma~\ref{hu:absorb}, yields a $(z_1, z_2)$-path $P_2$ with vertex-set $A \cup Z' \cup \{z_1, z_2\}$ which follows $(\chi(1), \ldots, \chi(t))$. Then, $P_2 \cup P_1$ forms a Hamilton cycle that follows $(\chi(1), \ldots, \chi(n))$. This holds for every mapping $\chi : [n] \to [n]$, implying that $(H_1, \ldots, H_n)$ is Hamilton-universal.
\end{proof}

\section*{AI declaration} The proof of Theorem~\ref{th::transversal} builds on arguments from~\cite{AH} and the proof of Theorem~\ref{th::universal} builds on arguments from~\cite{BMPS}. ChatGPT Plus was used to assist with the adaptation of the former to the setting of transversals and to assist with the adaptation of the latter to the setting of randomly perturbed graphs. The authors assume full responsibility for the content of this paper.

\end{document}